\documentclass[12pt, reqno]{amsart}

\usepackage{amsfonts}
\usepackage{amsmath,amssymb,amsthm,mathtools}
\usepackage{comment}
\usepackage{graphicx}
\usepackage{xcolor}
\usepackage{enumitem}
\usepackage[margin=1in,footskip=0.25in]{geometry}
\usepackage[backend=biber,
doi=false,
url=false,
eprint=false,
isbn=false]{biblatex}
\providecommand{\U}[1]{\protect\rule{.1in}{.1in}}
\newtheorem{theorem}{Theorem}

\newtheorem{definition}[theorem]{Definition}

\newtheorem{lemma}[theorem]{Lemma}

\newtheorem{remark}[theorem]{Remark}

\newcommand{\NN}{\mathbb{N}}
\newcommand{\one}{\mathbf{1}}
\newcommand{\norm}[1]{\left\lVert #1 \right\rVert}

\newcommand{\R}{\mathbb{R}}
\newcommand{\B}{\mathcal{B}}
\newcommand{\Ocal}{\mathcal{O}}

\newcommand{\Mcal}{\mathcal{M}}
\newcommand{\Ncal}{\mathcal{N}}

\begin{document}
\author[H. F\"uhr]{Hartmut F\"uhr}

\title{Phase retrieval for wavelet transforms in arbitrary dimensions}

\begin{abstract}
We consider the phase retrieval problem for wavelet transforms associated to general semidirect products $G = \mathbb{R}^n \rtimes H$. We show that if the associated quasi-regular representation is irreducible and square-integrable, there exists an admissible vector $f \in L^2(\mathbb{R}^n)$ such that every $g \in L^2(\mathbb{R}^n)$ can be recovered up to a unimodular scalar from the modulus $|W_f g|$ of its continuous wavelet transform. 

This follows from a stronger condition on $f$, called \textbf{operator recovery}, requiring that 
the conjugation action of $\pi$ on the rank-one  operator $f \otimes f$ generates a system with dense span in the space of Hilbert-Schmidt operators on $L^2(\mathbb{R}^n)$. 

We establish a general criterion characterizing such vectors, based on an explicit description of the commuting algebra of the conjugation action, and show  the existence of admissible wavelets that fulfill this condition. 
\end{abstract}

\maketitle
\section{Introduction}

\subsection{Wavelet phase retrieval in dimension one}

To set the stage, let us introduce the affine group $G = \mathbb{R} \rtimes \mathbb{R}^\times$ and its associated quasi-regular representation $\pi : G \to \mathcal{U}(L^2(\mathbb{R}))$ acting via
\[
[\pi(y,t)f](x) = |t|^{-1/2} f\left( \frac{x-y}{t} \right)~.  
\] Here $L^2(\mathbb{R})$ denotes the Hilbert space of complex-valued square-integrable functions on $\mathbb{R}$. The continuous wavelet transform associated to a suitable function $f \in L^2(\mathbb{R})$ is defined as 
\[
W_f g (x,a) = \langle g, \pi(x,a) f \rangle~.
\] Choosing a nonzero wavelet $f$ fulfilling the admissibility condition 
\begin{equation} \label{eqn:adm}
\int_{\mathbb{R}} \frac{|\widehat{f}(x)|^2}{|x|}dx < \infty
\end{equation}
results in a continuous wavelet transform 
\[
W_f : L^2(\mathbb{R}) \to L^2(G)~, g \mapsto W_f g
\] that is a scalar multiple of an isometry. Hence $g$ can be uniquely recovered from $W_f g$ using a wavelet inversion formula. In this context, the \textit{phase retrieval problem} addresses the question whether $g$ can already be recovered from the wavelet transform modulus $|W_f g|$ (taken pointwise), up to an unavoidable unimodular scalar factor. 

Wavelet phase retrieval was first systematically investigated by Mallat and Waldspurger \cite{mallat2015phase}, who showed that phase retrieval was possible for the so-called \textit{Cauchy wavelet} and signals contained in suitable Hardy spaces. Further positive results 
considered phase retrieval under additional assumptions on the signal, for example real-valuedness \cite{alaifari2017reconstructing,alaifari2024unique,fuehr2025cheeger} or bandlimitedness \cite{alaifari2023phase}. Other variations of the problem study recovery from sampled transforms and/or using multiple wavelets \cite{alaifari2024unique,Chen2026}. However, the existence of single wavelets that yield phase retrieval on the full complex-valued $L^2$-space has been open so far, even in dimension one. 

It is the main purpose of this paper to give a positive answer to this question. In fact, our results significantly exceed the one-dimensional phase retrieval result in several directions: We will treat continuous wavelet transforms in arbitrary dimensions, using a unified representation-theoretic approach, and we will derive the phase retrieval property from a stronger property, namely \textit{operator recovery}, which we explain in the next subsection. 

These additional features are not coincidental, but rather intimately linked: Operator recovery has a natural representation-theoretic formulation, which combines quite seamlessly with the well-developed representation-theoretic understanding of higher-dimensional continuous wavelet transforms; see e.g.  \cite{fuehr2005abstract}. These observations provided the starting point for the research presented in this paper. 

\subsection{Operator recovery and phase retrieval}

So far, complex analysis has provided the strongest existing tools for the study of phase retrieval, making it possible to exploit the fact that the Cauchy-Riemann equations prescribe a close relationship between phase and modulus of a holomorphic function; see e.g. \cite{MR4352645,MR4828017,MR4892763}. This connection has been used in particular in the analysis of phase retrieval for the short-time Fourier transform associated to the Gaussian; see e.g. \cite{grohs2019spectral,MR4352645,alaifari2019stable,wellershoff2024phase, bertolini20262}. Similar ideas have also  been employed for the one-dimensional Cauchy wavelet \cite{mallat2015phase}, where a suitable reweighting allows us to view the function $W_{\psi} f(x,a)$ as a holomorphic function of $z=x+ia$.  

In this paper we pursue an alternative approach to phase retrieval, which has been used with some success in the study of phase retrieval for finite group frames, see e.g. \cite{MR3901918,MR4202663,MR4632094,MR4883172}. 

The approach is best understood by appealing to an observation first noted in \cite{MR2549940}: Given any pair of functions $f,g$, one can rewrite the modulus square of a wavelet coefficient as  
\begin{eqnarray*}
 |W_f g (x,t) |^2 & = & \left| \langle g, \pi(x,t) f  \rangle \right|^2 \\ & = & \langle g, \pi(x,t) f \rangle \langle \pi(x,t) f , g \rangle \\  
 & = & \langle g \otimes g, \pi(x,t) \circ (f \otimes f) \circ \pi(x,t)^*  \rangle_{HS}~. 
\end{eqnarray*}
Here we used the notation $u \otimes v$ for the rank-one operator 
\[
L^2(\mathbb{R}) \ni g \mapsto \langle g, v \rangle u~,
\] for any pair $u,v \in L^2(\mathbb{R})$, as well as the Hilbert-Schmidt scalar product $\langle \cdot, \cdot \rangle_{HS}$ defined by
\[
\langle A, B \rangle_{HS} = \mathrm{tr}(AB^*)~.
\] 
The above computation allows us to reinterpret $|W_\psi f|^2$ as a \textit{linear} matrix coefficient associated to the \textit{conjugation representation} $\Pi: G \to \mathcal{U}(HS(L^2(\mathbb{R})))$ acting via
\[
\Pi(x,t) A = \pi(x,t) A \pi(x,t)^*~.
\] Indeed, writing
\[
\mathfrak{W}_A B(x,t) = \langle B, \Pi(x,t) A \rangle_{HS}
\] for any pair $A,B$ of Hilbert-Schmidt operators, we find that
\[
|W_f g(x,t)|^2 = \mathfrak{W}_{f \otimes f} (g \otimes g) (x,t)~.
\] Since $g$ can be recovered (up to unimodular scalars) from $g \otimes g$, phase retrieval is equivalent to injectivity of $\mathfrak{W}_{f \otimes f}$ on the subset $R_1 \subset HS(L^2(\mathbb{R}))$ consisting of all rank-one positive-semidefinite operators. Since this injectivity property on a nonlinear submanifold is hard to verify, we replace it by a significantly more stringent condition, which has the advantage of being amenable to a more standard representation-theoretic treatment: We ask that $\mathfrak{W}_{f \otimes f}$ is injective on all of $HS(L^2(\mathbb{R}))$. Clearly, any wavelet $f$ with this property guarantees phase retrieval for $W_f$. Note that this idea of viewing a nonlinear recovery problem as a \textit{linear} recovery problem within a larger space is also a crucial first step for the PhaseLift approach  \cite{MR3069958}. 

One quickly realizes that the considerations in the previous paragraphs immediately generalize to arbitrary unitary representations, leading to the following general definition:  
\begin{definition} \label{defn:operator_recovery}
Let $G$ denote a locally compact group, and $\pi : G \to \mathcal{U}(\mathcal{H}_\pi)$ a (strongly continuous) unitary representation on $\mathcal{H}_\pi$. Denote by $\Pi : G \to \mathcal{U}(HS(\mathcal{H}_\pi))$ the associated conjugation representation, 
\[
\Pi(x) A = \pi(x) A \pi(x)^*~, x \in G, A \in HS(\mathcal{H}_\pi)~.
\]
Let $f \in \mathcal{H}_\pi$. We say that \textrm{$f$ yields operator recovery} if the linear map 
\[ \mathfrak{W}_{f \otimes f} : HS(\mathcal{H}_\pi) \to C_b(G)~,\mathfrak{W}_{f \otimes f} A(x) = \langle A, \pi(x) f \otimes \pi(x) f \rangle_{HS} \] is injective, or equivalently, if the linear span of the rank-one operators $(\pi(x) f \otimes \pi(x) f)_{x \in G}$ is dense in $HS(\mathcal{H}_\pi)$.
\end{definition}

Note that the injectivity property described in the definition is a well-established concept in representation theory; a vector $f$ yields operator recovery if and only if $f \otimes f$ is a \textit{cyclic vector} for $\Pi$.
For the case where the underlying group is the Heisenberg group, acting via the Schr\"odinger representation, the operator $\mathfrak{W}_{f \otimes f}$ is also called  \textit{Berezin transform}, and its injectivity on $HS(L^2(\mathbb{R}))$ (and on more general Schatten-von-Neumann operator spaces) has already been characterized in \cite{MR3335510}. Subsection \ref{subsect:STFT} will explain in some detail how the criteria from \cite{MR3335510} fit in the framework of our paper. However, the question whether $\mathfrak{W}_{f \otimes f}$ can be injective in the wavelet setting has not been addressed so far. 

\subsection{Continuous wavelet transforms in $n$ dimensions}

Let us briefly recount the fundamental notions and results pertaining to higher-dimensional wavelet transforms. We will only present a sketch, and refer to \cite{fuehr2005abstract} for a more complete exposition. A subgroup $H< GL(n,\mathbb{R})$ is called an \textit{irreducibly admissible dilation group} if $\mathcal{O} = H^T \xi_0 = \{ h^T \xi_0 : h \in H \}$ is an open conull subset of $\mathbb{R}^n$, for a suitable $\xi_0 \in \mathbb{R}^n$, with the additional property that the associated stabilizer
\[
H_{\xi_0} = \{ h \in H : h^T \xi_0 = \xi_0 \}
\] is compact. It turns out that $H$ is necessarily a closed matrix group, hence carrying a natural locally compact topology. 

Given such an irreducibly admissible dilation group, we let $G = \mathbb{R}^n \rtimes H$ denote the group of affine mappings generated by $H$ and all translations. Its natural action on $\mathbb{R}^n$ gives rise to the quasi-regular representation 
\[
\left[  \pi(x,h) f \right] (y) = |{\rm det}(h)|^{-1/2} f(h^{-1}(y-x))~
\] acting on $L^2(\mathbb{R}^n)$, and to wavelet transforms via its matrix coefficients, namely by defining the wavelet transform of $g$ with respect to $f$ as the matrix coefficient $W_f g : G \to \mathbb{C}$, 
\[
W_f g(x,h) = \langle g, \pi(x,h) f \rangle~.
\] Each irreducibly admissible dilation group $H$ induces its own admissibility condition in the form of a suitable weight $w_H : \mathbb{R}^n \to \mathbb{R}^+$, a function that is continuous on $\mathcal{O}$. If $f \in L^2(\mathbb{R}^n)$ is any nonzero function fulfilling the \textit{admissibility condition}
\begin{equation} \label{eqn:adm_gen}
C_f = \int_{\mathbb{R}^n} |\widehat{f}(\xi)|^2 w_H(\xi) d\xi < \infty
\end{equation} one obtains the norm equality  
\[
\| W_f g \|_2^2 = C_f \| g \|_2^2~,
\] where the $L^2$-norm on the left refers to the left Haar measure on the semidirect product group $G$. In particular the linear wavelet transform $W_f : L^2(\mathbb{R}) \to L^2(G)$ is invertible. In this context, the wavelet phase retrieval problem can be stated completely analogously to the one-dimensional setting, by asking whether $g$ can already be recovered from the wavelet coefficient modulus $|W_f g|$, at least up to a unimodular scalar, and the results of our paper will provide wavelets $f$ for which this question can be answered in the positive. 

In order to properly appreciate the scope of our approach, note that the class of irreducibly admissible dilation groups $H< GL(n,\mathbb{R})$ quickly becomes intractable as $n$ grows, as witnessed by classification results for low dimensions \cite{MR1837417,MR3926957}, and for the subclass of abelian irreducibly admissible dilation groups \cite{MR1633179}. 

\subsection{Main contributions of the paper}

With the necessary terminology in place, we can now state our main goals. The first is a Fourier-side characterization of functions yielding operator recovery. 
\begin{theorem} \label{thm:rec_cond}
Let $H< GL(n,\mathbb{R})$ denote an irreducibly admissible dilation group with open dual orbit $\mathcal{O}$. Fix $\xi_0 \in \mathcal{O}$.
Given $f \in L^2(\mathbb{R}^n)$ such that $\widehat{f} \in L^\infty(\mathbb{R}^n)$, consider the family of functions $(\Phi_h)_{h \in H} \subset L^2(\mathbb{R}^n)$ given by 
\[
\Phi_h(s) = \widehat{f}(h^Ts) \overline{\widehat{f}(h^T(s+\xi_0))} ~,h \in H. 
\] Then $f$ yields operator recovery if and only if $\mathrm{span}(\Phi_h)_{h \in H}$ is dense in $L^2(\mathbb{R}^n)$. 
\end{theorem}

Finding functions that satisfy the spanning condition of Theorem \ref{thm:rec_cond} presents a considerable challenge in its own right. Fortunately, the next theorem establishes that solutions are available, thereby proving (to our knowledge, for the first time) phase retrieval for continuous wavelet transforms on the full $L^2$-space.

\begin{theorem} \label{thm:exists_vector}
Let $H< GL(n,\mathbb{R})$ denote an irreducibly admissible dilation group. 
There exists a function $f \in L^2(\mathbb{R}^n)$ that yields operator recovery and fulfills the admissibility condition (\ref{eqn:adm_gen}). 

As a consequence, the associated continuous wavelet transform $W_f: L^2(\mathbb{R}^n) \to L^2(G)$ is a multiple of an isometry, and has the phase retrieval property. 
\end{theorem}

\begin{remark}
In the current proof of Theorem \ref{thm:exists_vector}, imposing the additional condition of admissibility of $f$ neither simplifies the argument showing the phase retrieval condition, nor does it impose significant additional difficulties for the construction of $f$. 

For nonadmissible $f$, the wavelet transform $W_f$ remains an injective linear map, but there is no longer an explicit inversion formula available; equivalently, the system of wavelets is no longer a continuous tight frame. 
\end{remark}

The following remarks provide further context.

\begin{remark}
    The challenge of constructing vectors with associated phase retrieval guarantees can be illustrated by the fact that for any given irreducibly admissible dilation group $H$ with associated open dual orbit $\mathcal{O}$, it is very easy to identify wavelets $f$ which do \textrm{not} allow phase retrieval. 
    \begin{itemize}
        \item Any real-valued wavelet $f \in L^2(\mathbb{R}^n)$ fulfills the relation $\overline{W_f g} = W_f \overline{g}$, making $g$ and $\overline{g}$ indistinguishable by their wavelet coefficient magnitudes. This establishes for example that the Poisson wavelet, which has been shown to guarantee \textrm{wavelet sign retrieval} on the real Hilbert space $L^2(\mathbb{R},\mathbb{R})$ \cite{alaifari2024unique}, is not a viable candidate for wavelet phase retrieval on the complex space $L^2(\mathbb{R},\mathbb{C})$. 
        \item Another important class of counterexamples are bandlimited wavelets, an otherwise quite convenient type of wavelets for many purposes. More precisely, assume that $f \in L^2(\mathbb{R}^n)$ is such that $\widehat{f}$ is supported in a set $U$ with compact closure in the dual orbit $\mathcal{O}$.  Then $f$ does not yield phase retrieval:  Given such an $f$, there exists a compact subset $K \subset H$ such that $\mathrm{supp}(W_f f) \subset \mathbb{R}^n \times K$. Since $H$ itself is noncompact, there exists $h \in H \setminus KK^{-1}$. The covariance property of the wavelet transform yields $\mathrm{supp}(W_f \pi(0,h) f)\subset \mathbb{R}^n \times hK$. By choice of $h$, $K \cap hK = \emptyset$, hence $W_f f$ and $W_f \pi(0,h) f$ have disjoint supports. This implies
    \[
    |W_f (f + \pi(0,h) f)| = |W_f f|+ |W_f \pi(0,h)f| =  |W_f (f - \pi(0,h) f)|~,
    \] which is the desired counterexample. 
      \item A specific class of counterexamples in dimension one, for the dilation group $H = \mathbb{R}^*$, are wavelets in the Hardy space. I.e., assume that $f \in L^2(\mathbb{R})$ is such that $\mathrm{supp}(f) \subset \mathbb{R}^+$. We want to prove that $f$ does not do phase retrieval. 
       
      For this purpose, write any $g \in L^2(\mathbb{R})$ as $g = g_+ + g_-$, where $g_{\pm}$ are characterized by $\mathrm{supp}(g_+) \subset \mathbb{R}^+$ and $\mathrm{supp}(g_-) \subset - \mathbb{R}^+$. Assume that both $g_+,g_-$ are nonzero. Since the Fourier support of $\pi(0,a) f$ is contained in $\mathrm{sign}(a) \cdot \mathbb{R}^+$, it follows that 
      \begin{equation} \label{eqn:local_orbits}
      W_f g(x,a) = W_f g_+(x,a) ~~(a>0)~,~ W_f g(x,a) = W_f g_-(x,a) ~~(a<0)~.
      \end{equation} Now let $\tilde{g} = g_+ + i g_-$. Then  (\ref{eqn:local_orbits}) yields 
      $|W_f g| = |W_f \tilde{g}|$, even though $g$ and $\tilde{g}$ are not related by a global phase.

      This shows in particular that the Cauchy wavelet from \cite{mallat2015phase} does not do phase retrieval on all of $L^2(\mathbb{R})$.
    \end{itemize}

\end{remark}

\begin{remark} Wavelet systems are special cases of (continuous) group frames. The study of phase retrieval for group frames through the lens of representation theory has been ongoing for a while \cite{MR3901918,MR4632094,MR4883172,MR4517479}, with emphasis on finite groups acting on finite-dimensional spaces. So far, the only class, besides one-dimensional wavelet systems and time-frequency systems, of group frames in infinite dimensions for which phase retrieval has been established, are the systems associated to irreducible representations of connected, simply connected  nilpotent Lie groups \cite{MR4621025}.

Our results therefore significantly extend the reservoir of group frames with guaranteed phase retrieval properties.  
\end{remark}

\begin{remark}
    Cyclic vectors for the representation $\Pi$ also appear in the context of quantum harmonic analysis \cite{MR4619482}. Specifically, an operator $A \in HS(\mathcal{H}_\pi)$ is defined as \textit{2-regular} in \cite[Definition 5.28]{MR4619482} if and only if it is cyclic for $\Pi$. Hence our main results provide the existence of positive-semidefinite 2-regular operators of rank one, for the class of representations under consideration here. Note that \cite{MR4619482} specifically studies examples of affine groups and their quasi-regular representations that are in the realm of the current paper.
\end{remark}

\begin{remark}
As we already mentioned, operator recovery is a strictly stronger property than phase retrieval. A counterexample can be produced already for finite Heisenberg groups:
 Example 4.1.2 of \cite{bartusel2023injectivity} constructs a window $g \in \ell^2(\mathbb{Z}/4\mathbb{Z})$ that yields phase retrieval even though the STFT $V_g g$ of $g$ with respect to itself vanishes at certain points. As we will explain in more detail in Subsection \ref{subsect:STFT}, the everywhere nonvanishing of $V_gg$ precisely characterizes operator recovery. 
\end{remark}

\subsection{Overview of the paper}
The remainder of the paper is organized as follows: 
Section \ref{sect:prf_rc} is dedicated to the proof of Theorem \ref{thm:rec_cond}. Recalling that operator recovery is equivalent to cyclicity of the vector $f \otimes f$ for the conjugation representation $\Pi$, we first recall an equivalent characterization of cyclic vectors as \textit{separating vectors} of the commuting algebra. We then proceed to compute the commuting algebra of  $\Pi$, which requires several transformations and changes of variables designed to make the action of $\Pi$ more transparent. The description of the commuting algebra allows us to establish a sharp but somewhat technical characterization of operator recovery, namely Theorem \ref{thm:section-free}, from which the main result of the section follows easily. 
 We briefly compare this decomposition to the setting of the Schr\"odinger representation of the three-dimensional Heisenberg group, in Subsection \ref{subsect:STFT}. The representation-theoretic approach recovers the well-known sufficient conditions for phase retrieval \cite{grohs2020PR}, as well as the  injectivity conditions for the Berezin transform \cite{MR3335510}. Finally, Section \ref{sect:proof_exists} contains a proof of Theorem \ref{thm:exists_vector}.

\subsection{Usage of artificial intelligence}
Initially, Theorem \ref{thm:rec_cond} had been established for the one-dimensional case, leaving open the question whether there exist functions $f$ fulfilling the conditions formulated in the theorem. This existence is the subject of Theorem \ref{thm:exists_vector}, and its proof was first provided to G\"otz Pfander by ChatGPT 5.5 for the one-dimensional setting, and then graciously passed on to the author of this paper. The argument was found to be adaptable to higher dimensions, and subsequently Theorem \ref{thm:rec_cond} was generalized to higher dimensions as well. These adaptations were conceived by the author; the adaptation of Theorem \ref{thm:rec_cond} to the general case of nonfree dual actions used  assistance from ChatGPT 5.6. 

ChatGPT 5.6 and 6.0 Pro were also used to locate relevant literature, and to proofread draft versions. 

All LLM-generated material has been independently verified, validated, and rewritten by the author, who takes full responsibility for the mathematical content of the paper.

\section{Characterizing operator recovery}

\label{sect:prf_rc}

\label{sect:direct_integrals}

In this section we will prove Theorem \ref{thm:rec_cond}. Before we enter into the details, let us give a short overview of the course of argument in this section. The departure point is a well-known observation from the theory of operator algebras, relating spanning properties of a vector for a given operator algebra to separating properties with respect to its commuting algebra. In order to exploit this, we need to compute the commuting algebra of the conjugation representation $\Pi$. This task is achieved in several steps, leading to a sufficiently concrete description of $\Pi(G)'$. 

The following results concerning commuting algebras, Hilbert-Schmidt operators and similar tools of abstract harmonic analysis can be found in textbooks; we refer to \cite{MR458185} for a general introduction to the subject matter, or \cite[Chapter 7]{MR1397028} or \cite[Section 3.4]{fuehr2005abstract} for more condensed introductions.  


\subsection{Basic notions from Hilbert space and representation theory}

All scalar products occurring in this paper are linear in the first component.
Given Hilbert spaces $\mathcal{H},\mathcal{K}$, we let $\mathcal{B}(\mathcal{H},\mathcal{K})$ denote the space of bounded operators $\mathcal{H} \to \mathcal{K}$, and $HS(\mathcal{H},\mathcal{K})$ for the space of Hilbert-Schmidt operators $\mathcal{H} \to \mathcal{K}$, each endowed with its (complete) norm. We write $\mathcal{B}(\mathcal{H})$ resp. $HS(\mathcal{H})$ in the case $\mathcal{H} = \mathcal{K}$. 

Given a set $A \subset \mathcal{B}(\mathcal{H})$, we let $A'$ denote the \textit{commuting algebra} of $A$, i.e.  
\[
A' = \{ B \in  \mathcal{B}(\mathcal{H}) : \forall T \in A: BT=TB \}~.
\] If $B$ is closed under taking adjoints, $A'$ is a \textit{von Neumann algebra}, i.e. a $*$-subalgebra of $\mathcal{B}(\mathcal{H})$ that is closed in the strong operator topology. 

Now assume that $\Pi$ is a strongly continuous unitary representation acting on $\mathcal{H}$, and that $A = \Pi(G)$.  Then $A'$ is just the commuting algebra of $\Pi$, whereas the \textit{bicommutant} $A'' = (A')'$ is the closure of $\textrm{span} (\Pi(G))$ in the strong operator topology, by von Neumann's double commutant theorem. 
As a consequence of density in the strong operator topology, a vector $f \in \mathcal{H}$ is cyclic for $\Pi$ if and only if it is cyclic for the algebra $\Pi(G)''$, where the latter property means that $\{ A f : A \in \Pi(G)'' \} \subset \mathcal{H}$ is norm-dense. 

For the purpose of characterizing cyclic vectors, there is a fundamental result using the notion of a \textit{separating vector}: Given any subspace $A \subset \mathcal{B}(\mathcal{H})$,  $\eta \in \mathcal{H}$ is called separating for $A$ if the linear map $A \ni T \mapsto T \eta\in \mathcal{H}$ is injective.  We then have the following criterion for von Neumann algebras, see \cite[Proposition 3.19]{MR548728}:
\begin{lemma}
Let $A \subset \mathcal{B}(\mathcal{H})$ denote a von Neumann algebra, and $\eta \in \mathcal{H}$. Then $\eta$ is cyclic for $A$ if and only if $\eta$ is separating for $A'$.
\end{lemma}

We next recall the basic structures and results related to direct integral decompositions. 
Given a family $(\mathcal{H}_x)_{x \in X}$ of separable
Hilbert spaces indexed by elements of a Borel space $X$, a \textit{vector field}
is a cross-section, i.e. a mapping $\eta : X \to \bigcup_{x \in X} \mathcal{H}_x$ satisfying $\eta(x) \in \mathcal{H}_x$
for all $x \in X$. A \textit{
measurable structure} on $(\mathcal{H}_x)_{x \in X}$ is a family of
vector fields $(e^n_x)_{x \in X}$ $(n \in \NN)$ having the
properties
\begin{itemize}
 \item For all $m,n$, the mapping $x \mapsto \langle e_x^m,
 e_x^n \rangle$ is Borel.
 \item For all $x \in X$, the family $(e_x^n)_{n \in \NN}$ is
 total in $\mathcal{H}_x$.
\end{itemize}
If a measurable structure exists, $(\mathcal{H}_x)_{x \in X}$ is a
{\bf measurable field of Hilbert spaces}. Vector fields
$(\eta_x)_{x \in X}$ are defined to be measurable (with respect to the measurable structure) if all mappings
$x \mapsto \langle \eta_x, e_x^m \rangle$ are Borel. 

If a Borel measure $\mu$ is given in addition to the measurable structure, the direct integral space $\mathcal{H}^\oplus =
\int_X^{\oplus} \mathcal{H}_x d\mu(x)$ is given as the space of
measurable vector fields $(\eta_x)_{x \in X}$ satisfying
\[ \int_X \| \eta_x \|^2 d\mu(x) < \infty ~~,\]
where, as usual, $\mu$-almost everywhere agreeing fields are
identified. $\mathcal{H}^\oplus$ is a Hilbert space with scalar product
\[ \langle (\eta_x)_{x \in X} , (\varphi_x)_{x \in X} \rangle =
\int_X \langle \eta_x, \varphi_x \rangle d\mu(x) ~~.\]
A particularly simple class of direct integral spaces is obtainable via product measures. Specifically, Fubini's theorem allows to view any $\mathbf{F} \in L^2(\mathbb{R}^n \times \mathbb{R}^n)$ as a family $ (\mathbf{F}_u)_{u \in \mathbb{R}^n}$, with $\mathbf{F}_u = \mathbf{F}(u,\cdot) \in L^2(\mathbb{R}^n)$ almost everywhere. Picking any constant family $(e_u^n)_{n \in \mathbb{N}, u\in \mathbb{R}^n} = (e^n)_{n \in \mathbb{N}} $ of orthonormal bases in $L^2(\mathbb{R}^n)$ as measurable structure allows to verify that the family $(F_u)_{u \in \mathbb{R}^n}$ is indeed measurable in the sense of direct integrals, and we obtain the canonical identification
\begin{equation} \label{eqn:L2_dirint}
L^2(\mathbb{R}^n \times \mathbb{R}^n) \cong \int_{\mathbb{R}^n}^\oplus L^2(\mathbb{R}^n) du~,
\end{equation} with $du$ denoting Lebesgue measure used to define the direct integral space. 

\textit{Measurable operator fields} are families of bounded operators
$T_x: \mathcal{H}_x \to K_x$ between two measurable fields of Hilbert spaces, fulfilling the additional requirement that $x \mapsto \langle
\eta_x , T_x \varphi_x \rangle$ is measurable for all measurable
vector fields $\eta, \varphi$.
In order to check this property it is sufficient to plug in elements of the
respective measurable structures for $\eta$ and $\varphi$.
It is straightforward to verify that a measurable operator field $(T_x)_{x \in X}$ satisfying $\mathrm{ess\, sup}_{x \in X} \| T_x \|_{op} < \infty$ defines a bounded operator 
\[
\int_{X}^\oplus T_x^\oplus : \int_X^\oplus \mathcal{H}_x d\mu(x) \to \int_X^\oplus K_x d\mu(x)~,~(\eta_x)_{x \in X} \mapsto (T_x \eta_x)_{x \in X}~.
\]  Any operator between direct integral spaces that arises in this way is called \textit{decomposable}.

\subsection{Specializing to the conjugation action $\Pi$}

We return to the semidirect product $
G=\R^n\rtimes H,
$ with an irreducibly admissible matrix group $H$. Hence  the transpose action of \(H\) on \(\R^n\) has a conull open orbit
\[
\Ocal=H^T\xi_0
\]
for some fixed \(\xi_0\in\Ocal\).  The stabilizer at \(\xi_0\) is denoted as
\[
K=H_{\xi_0}
 =\{k\in H:k^T\xi_0=\xi_0\},
\]
and our assumption on $H$ yields that $K$ is compact. The associated quotient map is denoted,
\[
q:H\longrightarrow\Ocal,
\qquad q(h)=h^T\xi_0;
\]
its fibres are the cosets \(Kh\).  The following
standard measure class is used throughout: if \(dh\) is a Haar measure on
\(H\), then, for a Borel set \(E\subset\Ocal\),
\begin{equation}\label{eq:null-transfer}
 |E|=0
 \quad\Longleftrightarrow\quad
 dh\bigl(q^{-1}(E)\bigr)=0~;
\end{equation}
see the proof of \cite[Theorem 13]{MR1419174}

We consider the quasiregular representation in Fourier variables,
\[
(\widehat\pi(x,h)f)(\xi)
 =|\det h|^{1/2}e^{-2\pi i x\cdot\xi}f(h^T\xi),
\]
acting on \(L^2(\mathbb{R}^n)\). We warn the reader that throughout this section we will work exclusively in the Fourier domain, and outside of this section, the results obtained here will be applied to $\widehat{f}$ rather than $f$. However, we refrain from making this distinction visible in the notation of this section. 

Throughout the following we will identify Hilbert-Schmidt operators on $L^2(\mathbb{R}^n)$ with square-integrable integral kernels $K \in L^2(\mathbb{R}^n \times \mathbb{R}^n)$, via the unitary isomorphism 
\[
L^2(\mathbb{R}^n \times \mathbb{R}^n) \to HS(L^2(\mathbb{R}^n))~,~K \mapsto T_K, (T_K f)(x) = \int_{\mathbb{R}^n} K(x,y) f(y) dy~.  
\] 

Then the conjugation representation of $\widehat{\pi}$ on Hilbert--Schmidt kernels is computed as 
\begin{equation}\label{eq:kernel-action}
(\widehat{\Pi}(x,h)F)(\xi,\eta)
 =|\det h|e^{2\pi i x\cdot(\eta-\xi)}
   F(h^T\xi,h^T\eta).
\end{equation}

We want to diagonalize $\widehat{\Pi}$ over the translation subgroup $\mathbb{R}^n \times \{ \mathrm{id} \} \subset G$. For this purpose, $\widehat{\Pi}$ is transformed using a suitable change of coordinates. 

The linear change of variables
\[
\Psi:\mathbb{R}^n \times \mathbb{R}^n \to \mathbb{R}^n \times \mathbb{R}^n,
\qquad
\Psi(\xi,\eta)=(\eta-\xi,\xi),
\]
is a bijection with inverse
\[
\Psi^{-1}(u,\xi)=(\xi,\xi+u).
\]
Its real Jacobian has absolute value one. Thus
\[
\mathcal J:L^2(\mathbb{R}^n \times \mathbb{R}^n)\longrightarrow L^2(\mathbb{R}^n \times \mathbb{R}^n),
\qquad
(\mathcal JK)(u,\xi)=K(\xi,\xi+u),
\]
is unitary. 
Now define the unitarily equivalent representation $\widetilde{\Pi}$ as
\[
\widetilde \Pi(x,h)
 =\mathcal J \widehat{\Pi}(x,h)\mathcal J^{-1}.
\]
Its action is now computed explicitly. For this purpose it is useful to appeal to (\ref{eqn:L2_dirint}), and regard $\mathbf{F} \in L^2(\mathbb{R}^n \times \mathbb{R}^n)$ as a family $(\mathbf{F}_u)_{u \in \mathbb{R}^n}$.  Then, for almost every \(u, \xi \in\mathbb{R}^n\),
\[
\begin{aligned}
(\widetilde \Pi(x,h)\mathbf F)_u(\xi)
 &=\bigl(\mathcal J \widehat{\Pi}(x,h)\mathcal J^{-1}\mathbf F\bigr)
      (u,\xi)\\
 &=\bigl(\widehat{\Pi}(x,h)\mathcal J^{-1}\mathbf F\bigr)
      (\xi,\xi+u)\\
 &=|\det h|e^{2\pi i x\cdot((\xi+u)-\xi)}
   (\mathcal J^{-1}\mathbf F)
      (h^T\xi,h^T(\xi+u))\\
 &=|\det h|e^{2\pi i x\cdot u}
   \mathbf F\bigl(h^Tu,h^T\xi\bigr).
\end{aligned}
\]
In the last line we used
\[
h^T(\xi+u)-h^T\xi=h^Tu.
\]
Equivalently,
\begin{equation}\label{eq:S-translation-model}
(\widetilde \Pi(x,h)\mathbf F)_u(\xi)
 =|\det h|e^{2\pi i x\cdot u}
   \mathbf F_{h^Tu}(h^T\xi).
\end{equation}

This can be rewritten in terms of $\widehat{\pi}$: 
\begin{equation}\label{eq:S-fiber-form}
(\widetilde{\Pi}(x,h)\mathbf F)_u
 =|\det h|^{1/2} e^{2 \pi i x \cdot u} \widehat{\pi}(0,h) (\mathbf F_{h^Tu})~.
\end{equation}
Note that $h$ both acts \textit{within} the fibre, via $\widehat{\pi}(0,h)$, and \textit{permutes} fibres, via the action on the subscript of $F$. Hence this formula does not provide a direct integral decomposition of $\widehat{\Pi}$, i.e. a description of $\widehat{\Pi}(x,h)$ as a decomposable operator. Nevertheless 
this formula will turn out to be the key to determining the commuting algebra, see Lemma \ref{lem:commutant-identification} below. Before we formulate and prove this result, we establish a technical lemma, which we expect to be folklore. Its proof is included for the sake of self-containedness. 

\begin{lemma}\label{lem:ae-invariance}
Let \(\mathcal H\) be a separable Hilbert space, $H$ a second countable locally compact group, and
\[
C:H\longrightarrow\B(\mathcal H)
\]
be weakly measurable and essentially bounded.  Assume that, for every
fixed \(g\in H\),
\[
C(hg)=C(h)
\quad\text{for Haar-a.e. }h\in H.
\]
Then there exists \(C_0\in\B(\mathcal H)\) such that
\[
C(h)=C_0
\quad\text{for Haar-a.e. }h\in H.
\]
\end{lemma}

\begin{proof}
Choose a countable dense set \((e_j)_{j\ge1}\) in \(\mathcal H\).
For \(j,\ell\ge1\), put
\[
c_{j\ell}(h)=\langle C(h)e_j,e_\ell\rangle.
\]
For every fixed \(g\), the equality
\(c_{j\ell}(hg)=c_{j\ell}(h)\) holds for almost every \(h\).  The set
\[
E_{j\ell}
 =\{(h,g)\in H\times H:c_{j\ell}(hg)\ne c_{j\ell}(h)\}
\]
is measurable.  By Fubini's theorem, it has product measure zero.
Hence, for almost every \(h_0\),
\[
c_{j\ell}(h_0g)=c_{j\ell}(h_0)
\quad\text{for almost every }g.
\]
Choose one \(h_0\) for which this holds simultaneously for all
\(j,\ell\), and for which \(\|C(h_0)\|\) is bounded by an essential
bound for \(C\).  Since \(g\mapsto h_0g\) preserves the Haar measure
class, it follows that
\[
c_{j\ell}(h)=c_{j\ell}(h_0)
\quad\text{for almost every }h
\]
for all \(j,\ell\).  Taking \(C_0=C(h_0)\) and using density of the
\(e_j\)'s proves the assertion.
\end{proof}

For the following lemma, we introduce the representation $\tau= \widehat{\pi}|_K$. Note in particular that its commuting algebra $\tau(K)'$ is a $*$-subalgebra of $\mathcal{B}(L^2(\mathbb{R}^n))$ that is closed in the strong operator topology.

\begin{lemma}\label{lem:commutant-identification}
There is a canonical unital \(*\)-isomorphism
\[
\Theta : \tau(K)'\longrightarrow\widetilde \Pi(G)'.
\]
For \(A_0\in\tau(K)'\), the corresponding decomposable operator has
fiber
\begin{equation}\label{eq:AfromA0}
A_{q(h)}=\widehat{\pi}(0,h)^* A_0 \widehat{\pi}(0,h).
\end{equation}
The right-hand side is independent of the choice of \(h\) with the
prescribed value of \(q(h)\).
\end{lemma}

\begin{proof}
Note that any operator $T$ commutes with $\widetilde{\Pi}(G)$ if and only if it commutes both with $\widetilde{\Pi}(\mathbb{R}^n \times \{ \mathrm{id} \})$ and with $\widetilde{\Pi}(\{ 0 \} \times H)$, since these two subgroups generate $G$.
We first exploit commutation with respect to translations.
 A closer inspection of (\ref{eq:S-fiber-form}) yields that the restriction of $\widetilde{\Pi}$ to the translation subgroup $\mathbb{R}^n \times \{ \mathrm{id} \}$ decomposes over the direct integral
 \[
  L^2(\mathbb{R}^n \times \mathbb{R}^n) \simeq \int_{\mathbb{R}^n} L^2(\mathbb{R}^n) du~~;
 \] the action of $\pi(x,\mathrm{id})$ over the fiber associated to $u \in \mathbb{R}^n$ is precisely given by the character $x \mapsto e^{2 \pi i x \cdot u}$. This is nothing but the so-called \textit{canonical decomposition} of $\widetilde{\Pi}|_{\mathbb{R}^n}$, in the sense of \cite[Section 2.B]{MR4249450}. Consequently, the operators commuting with all
translations are precisely the decomposable operators \cite[Proposition 1.H.4]{MR4249450}. Thus every element of
\(\mathsf{A} \in \widetilde \Pi (\R^n \times \{ \mathrm{id} \})'\) has the form
\begin{equation} \label{eqn:decomp_A}
\mathsf A=\int_{\Ocal}^{\oplus}A_u\,du,
\end{equation}
where \(u\mapsto A_u\in\B(L^2(\mathbb{R}^n))\) is a measurable, essentially
bounded operator field. 

Now we can exploit the requirement that $\mathsf{A}$ commutes with $\widetilde{\Pi}(\{ 0 \} \times H)$ to derive an additional covariance condition.  Comparing \(\mathsf A\widetilde \Pi(0,h)\) and
\(\widetilde \Pi(0,h)\mathsf A\) in \eqref{eq:S-fiber-form} gives the
following precise condition:
\begin{equation}\label{eq:covariance-ae}
A_u \widehat{\pi}(0,h) =\widehat{\pi}(0,h) A_{h^Tu}
\quad\text{for Lebesgue-a.e. }u\in\Ocal,
\end{equation}
for every fixed \(h\in H\). Note however that the exceptional null set in
\eqref{eq:covariance-ae} is allowed to depend on \(h\). In summary, (\ref{eqn:decomp_A}) and (\ref{eq:covariance-ae}) characterize elements of $\widetilde{\Pi}(G)'$, and we will now employ this to prove the lemma. 

First let \(A_0\in\tau(K)'\).  If \(q(h')=q(h)\), then
\(h'=kh\) for some \(k\in K\). Then by definition of $\tau$, we obtain
\[
\widehat{\pi}(0,h')^* A_0\widehat{\pi}(0,h')
 =\widehat{\pi}(0,h)^* \tau(k)^*A_0\tau(k) \widehat{\pi}(0,h)
 =\widehat{\pi}(0,h)^* A_0 \widehat{\pi}(0,h)~,
\]
where the last equality used $A_0 \in \tau(K)'$. 
Thus \eqref{eq:AfromA0} is indeed well-defined. 

To see measurability pick a Borel cross-section
\(\sigma:\Ocal\to H\) of \(q\), which is available by \cite{MR230837}, and use the fact that compositions of Borel maps are again Borel. Furthermore, by construction
\[ \| A_{q(h)} \| = \|A_0\|~. \] Hence the argument so far establishes that $\Theta: \tau(K)' \to \mathcal{B}(L^2(\mathbb{R}^n \times \mathbb{R}^n))$ is a well-defined linear isometry. One easily verifies that $\Theta$ is indeed a $\ast$-homomorphism. 

We next show $\Theta(\tau(K')) \subset \widetilde{\Pi}(G)'$. First note that $\Theta(A_0)$ is decomposable and therefore commutes with translations.
For \(u=q(g) \in \mathcal{O} \) and \(h\in H\), note that $q(gh) = (gh)^T \xi_0 = h^T u$. 
Using this observation and well-definedness of (\ref{eq:AfromA0}), we find that 
\begin{eqnarray*}
A_u \widehat{\pi}(0,h) &  = & \widehat{\pi}(0,g)^* A_0 \widehat{\pi}(0,g) \widehat{\pi}(0,h) \\
& = & \pi(0,h) \pi(0,gh)^* A_0 \pi(0,gh)  \\
& = & \pi(0,h) A_{h^T u}~,
\end{eqnarray*} in fact pointwise for this chosen
representative. Hence the resulting decomposable operator belongs to
\(\widetilde \Pi(G)'\), and 
 $\Theta$ is an injective unital
\(*\)-homomorphism \(\tau(K)'\to\widetilde \Pi(G)'\).

For surjectivity, let $\mathsf A \in \widetilde{\Pi}(G)'$. In particular, 
\[
\mathsf A=\int_{\Ocal}^{\oplus}A_u\,du~.
\]
Choose a measurable representative of the field \(u\mapsto A_u\), and
define, for Haar-a.e. \(h\),
\begin{equation}\label{eq:Ch}
C(h) = \pi(0,h)A_{q(h)}\pi(0,h)^*,
\end{equation} which can be viewed as an attempt to solve the defining equation (\ref{eq:AfromA0}) for $A_0$.
By \eqref{eq:null-transfer}, $C$ is defined on a conull subset of
\(H\); it is weakly measurable and essentially bounded.  Fix
\(g\in H\).  
Then the a.e. covariance relation (\ref{eq:covariance-ae}) yields 
\[
\begin{aligned}
C(hg)
 &= \widehat{\pi}(0,hg) A_{q(hg)} \widehat{\pi}(0,hg)^* = \widehat{\pi}(0,hg) A_{g^Tq(h)} \widehat{\pi}(0,g)^* \widehat{\pi}(0,h)^* \\
 & = \widehat{\pi}(0,hg) \widehat{\pi}(0,g)^* A_{q(h)} \widehat{\pi}(0,h)^* = C(h)
\end{aligned}
\]
for Haar-a.e. \(h\).  Lemma~\ref{lem:ae-invariance} therefore gives
an operator \(A_0\in\B(L^2(\mathbb{R}^n))\) such that
\[
C(h)=A_0
\quad\text{for Haar-a.e. }h.
\]

For each fixed \(k\in K\), (\ref{eq:Ch}) and the definition of $\tau$ give, for Haar-a.e. \(h\),
\[
C(kh)=\tau(k)C(h)\tau(k)^{-1}.
\]
Both \(C(h)=A_0\) and \(C(kh)=A_0\) hold on conull sets, since left
translation preserves Haar null sets.  Hence
\[
A_0=\tau(k)A_0\tau(k)^{-1}.
\]
As this argument is valid for each fixed \(k\in K\), we obtain
\(A_0\in\tau(K)'\).  Finally, \eqref{eq:Ch} implies
\[
A_{q(h)}=\widehat{\pi}(0,h)^* A_0 \widehat{\pi}(0,h)
\]
for Haar-a.e. \(h\). Hence $\mathsf{A} = \Theta(A_0)$ is shown.
\end{proof}

\subsection{The rank-one vector and essential totality}

Let \(f\in L^2(\mathbb{R}^n)\). The image of $f \otimes f$ (or rather its integral kernel) under the operator $\mathcal{J}$ is then given by the vector field
\begin{equation}\label{eq:bu}
b_u(\xi)=f(\xi)\overline{f(\xi+u)},
\qquad \xi\in\mathbb{R}^n.
\end{equation}
Since $\mathcal{J}$ intertwines $\widehat{\Pi}$ and $\widetilde{\Pi}$, it follows that $f \otimes f$ is cyclic for $\widehat{\Pi}$ if and only if $(b_u)_{u \in \mathbb{R}^n}$ is cyclic for $\widetilde{\Pi}$.
For Haar-a.e. \(h\), define
\begin{equation}\label{eq:Phi-intrinsic}
\Psi_h=\widehat{\pi}(0,h) b_{q(h)}\in L^2(\mathbb{R}^n)~,
\end{equation}
which evaluates to the function
\begin{equation}\label{eq:Phi-formula}
\Psi_h(s)
 =|\det h|^{1/2}f(h^Ts)
   \overline{f\bigl(h^T(s+\xi_0)\bigr)},
\qquad s\in\mathbb{R}^n~.
\end{equation}
The map \(h\mapsto\Psi_h\) is a strongly measurable
\(L^2(\mathbb{R}^n)\)-valued field, defined up to a Haar-null set.  For every fixed
\(k\in K\), direct computation using $k^T \xi_0 = \xi_0$ leads to 
\begin{equation}\label{eq:Phi-equivariance-ae}
\Psi_{kh}=\tau(k)\Psi_h
\quad\text{for Haar-a.e. }h\in H.
\end{equation}

For a measurable field \(\Psi:H\to L^2(\mathbb{R}^n)\), define its
\emph{essential orthogonal complement} by
\begin{equation}\label{eq:Nphi}
\Ncal_\Psi
 =\{v\in L^2(\mathbb{R}^n):
       \langle v,\Psi_h\rangle=0
       \text{ for Haar-a.e. }h\in H\},
\end{equation}
and its \emph{essential closed linear span} by
\begin{equation}\label{eq:Mphi}
\Mcal_\Psi=\Ncal_\Psi^\perp.
\end{equation}
We call \(\Psi\) \emph{essentially total} if
\(\Mcal_\Psi=L^2(\mathbb{R}^n)\), or equivalently if
\(\Ncal_\Psi=\{0\}\).  Note that this definition is unchanged if \(\Psi_h\)
is modified on a Haar-null set.

\begin{lemma}\label{lem:essential-span-properties}
For the field \(h\mapsto\Psi_h\) defined above:
\begin{enumerate}[label=\textup{(\roman*)}]
\item \(\Psi_h\in\Mcal_\Psi\) for Haar-a.e. \(h\);
\item both \(\Ncal_\Psi\) and \(\Mcal_\Psi\) are invariant under
      \(\tau(K)\);
\item the projection \(P_{\Ncal_\Psi}\) belongs to \(\tau(K)'\) and
      satisfies
      \[
      P_{\Ncal_\Psi}\Psi_h=0
      \quad\text{for Haar-a.e. }h.
      \]
\end{enumerate}
\end{lemma}

\begin{proof}
The subspace \(\Ncal_\Psi\) is closed.  Since \(L^2(\mathbb{R}^n)\) is separable,
choose a countable dense set \((v_j)_{j\ge1}\) in
\(\Ncal_\Psi\).  For each \(j\),
\(\langle v_j,\Psi_h\rangle=0\) outside a null set depending on $j$.  Removing the
countable union of these null sets, we obtain
\(\Psi_h\perp\Ncal_\Psi\), and hence
\(\Psi_h\in\Mcal_\Psi\), for almost every \(h\).  This proves
\textup{(i)}.

Let \(v\in\Ncal_\Psi\) and fix \(k\in K\).  By
\eqref{eq:Phi-equivariance-ae},
\[
\langle\tau(k)v,\Psi_h\rangle
 =\langle v,\tau(k^{-1})\Psi_h\rangle
 =\langle v,\Psi_{k^{-1}h}\rangle
\]
for almost every \(h\).  Since left translation by \(k^{-1}\)
preserves Haar-null sets, the last expression vanishes for almost every
\(h\).  Thus \(\tau(k)v\in\Ncal_\Psi\).  Applying the same argument to
\(k^{-1}\) gives equality, so \(\Ncal_\Psi\), and therefore also its
orthogonal complement \(\Mcal_\Psi\), is \(K\)-invariant.  This proves
\textup{(ii)}.  Since a closed subspace and its orthogonal complement
are both invariant under a unitary representation, its orthogonal
projection commutes with that representation.  Part \textup{(iii)} now
follows from \textup{(i)}.
\end{proof}

\subsection{A sharp cyclicity criterion}

\begin{theorem}
\label{thm:section-free} Assume that $H$ is irreducibly admissible. 
Let \(f\in L^2(\mathbb{R}^n)\), and let \(f\otimes f\) denote the associated
rank-one Hilbert--Schmidt operator.  Define the measurable field
\(h\mapsto\Psi_h\) by \eqref{eq:Phi-intrinsic}, equivalently by
\eqref{eq:Phi-formula}, for Haar-a.e. \(h\).  Then the following are
equivalent:
\begin{enumerate}[label=\textup{(\roman*)}]
\item \(f\otimes f\) is cyclic for the conjugation representation
      \(\widehat{\Pi}\);
\item \(h\mapsto\Psi_h\) is essentially total in \(L^2(\mathbb{R}^n)\),
      that is,
      \[
      \Ncal_\Psi=\{0\};
      \]
\item whenever \(v\in L^2(\mathbb{R}^n)\) satisfies
      \[
      \langle v,\Psi_h\rangle=0
      \quad\text{for Haar-a.e. }h\in H,
      \]
      one has \(v=0\).
\end{enumerate}
\end{theorem}

\begin{proof}
Let \(b=(b_u)\) denote the vector corresponding to \(f\otimes f\) via (\ref{eq:bu}). Then
\(f\otimes f\) is cyclic for \( \widehat{\Pi}\) if and only if \(b\) is separating
for \(\widetilde \Pi(G)'\).

Let \(A_0\in\tau(K)'\), and let \(\mathsf A\in\widetilde \Pi(G)'\) be
the corresponding decomposable operator from
Lemma~\ref{lem:commutant-identification}.  For Haar-a.e. \(h\),
\[
\begin{aligned}
\widehat{\pi}(0,h) (\mathsf A b)_{q(h)}
 &= \widehat{\pi}(0,h) A_{q(h)}b_{q(h)}\\
 &=\widehat{\pi}(0,h) \widehat{\pi}(0,h)^* A_0 \widehat{\pi}(0,h) b_{q(h)}\\
 &=A_0\Psi_h.
\end{aligned}
\]
Using the null-set correspondence \eqref{eq:null-transfer}, we obtain
\begin{equation}\label{eq:annihilator-equivalence}
\mathsf A b=0
\quad\Longleftrightarrow\quad
A_0\Psi_h=0
\text{ for Haar-a.e. }h\in H.
\end{equation}
Consequently, \(b\) is separating for \(\widetilde \Pi(G)'\) if and only
if
\begin{equation}\label{eq:separating-tau}
A_0\in\tau(K)',\qquad
A_0\Psi_h=0\text{ for a.e. }h
\quad\Longrightarrow\quad
A_0=0.
\end{equation}

Assume first that \(\Psi\) is essentially total.  If
\(A_0\Psi_h=0\) for almost every \(h\), then \(A_0\) vanishes on the
closed span of \(\{\Psi_h:h\in E\}\) for any conull set \(E\) on which
the vector-valued equality holds.  The orthogonal complement of that
span is contained in \(\Ncal_\Psi=\{0\}\); hence the span is dense in
\(L^2(\mathbb{R}^n)\), and continuity gives \(A_0=0\).  Thus
\eqref{eq:separating-tau} holds, so \(f\otimes f\) is cyclic.

Conversely, assume that \(\Psi\) is not essentially total.  Then
\(\Ncal_\Psi\ne\{0\}\).  By
Lemma~\ref{lem:essential-span-properties}, the nonzero projection
\[
P=P_{\Ncal_\Psi}
\]
belongs to \(\tau(K)'\) and satisfies
\[
P\Psi_h=0
\quad\text{for Haar-a.e. }h.
\]
Thus \eqref{eq:separating-tau} fails.  Hence \(f\otimes f\) is not
cyclic.  This proves the equivalence of \textup{(i)} and
\textup{(ii)}; the equivalence of \textup{(ii)} and \textup{(iii)} is
just the definition of essential totality.
\end{proof}

\subsection{Proof of Theorem \ref{thm:rec_cond}}

Define the family $(\Phi_h)_{h \in H} \subset L^2(\mathbb{R}^n$ via
\begin{equation} \label{eqn:Phi_Psi}
\Phi_h(s) = \widehat{f}(h^T s) \overline{\widehat{f}(h^T (s+\xi_0))} = |\det{h}|^{-1/2} \Psi_h (s)\,.
\end{equation}

Comparing (iii) of Theorem \ref{thm:section-free} with the cyclicity condition in Theorem \ref{thm:rec_cond}, we find that we need to prove the following equivalence, for all $v \in L^2(\mathbb{R}^n)$
\[
\langle v, \Phi_h \rangle = 0~,~\forall h \in H \Longleftrightarrow \langle v, \Psi_h \rangle = 0 \mbox{ a.e. } h\in H~. 
\]
Equation (\ref{eqn:Phi_Psi}) and the fact that $|\det(h)|$ vanishes nowhere on $H$ immediately establish that this equivalence holds once we show that the map $h \mapsto \Phi_h$ is continuous with respect to the norm topology. However, under the assumptions on $f$ we have that $\widehat{f} \in L^2(\mathbb{R}^n) \cap L^\infty(\mathbb{R}^n)$. The desired continuity statement can then be seen by rewriting
\[
\Phi_h(s) - \Phi_{g}(s) = \widehat{f}(h^T s) \left( \overline{\widehat{f}(h^T (s+\xi_0))} - \overline{\widehat{f}(g^T (s+\xi_0))} \right) + \overline{\widehat{f}(g^T(s+\xi_0))}\left( \widehat{f}(h^T s) - \widehat{f}(g^T s) \right)~.
\] Strong continuity of the dilation action of $H$ on $L^2(\mathbb{R}^n)$ implies that each of the difference terms in the brackets converges to zero in $L^2$-norm as $g \to h$, and control over the $L^\infty$-norm of $\widehat{f}$ then ensures that the products also converge.

\subsection{Characterizing operator recovery for the Schr\"odinger representation}

\label{subsect:STFT}

We realize the Heisenberg group as
\[
\mathbb{H}=\R^3
\]
with multiplication
\[
(x,\omega,t)\cdot(x',\omega',t')
=
\left(
 x+x',\,
 \omega+\omega',\,
 t+t'+\frac12(x'\omega-x\omega')
\right).
\] The center of this group is given by $Z = \{0 \} \times \{ 0 \} \times \mathbb{R}$.

The Schr\"odinger representation of $\mathbb{H}$ acts via
\[ \pi(x,\omega,t)
=
e^{2\pi it}e^{\pi ix\omega}T_xM_\omega.
\] It is irreducible, and square-integrable modulo the center. Letting $\Pi$ denote the conjugation representation on $HS(L^2(\mathbb{R}))$, and using the same identification $HS(L^2(\mathbb{R})) \cong L^2(\mathbb{R}^2)$, explicit calculation leads to 
\begin{equation}
(\Pi(x,\omega,t)K)(y,z)
=
e^{2\pi i\omega(y-z)}K(y-x,z-x).
\end{equation}

We next use a linear change of coordinates
\[
\vartheta: \mathbb{R}^2 \to \mathbb{R}^2, \qquad (y,z) \mapsto (u,v)~, u=y-z,
\qquad
v=\frac{y+z}{2},
\] and denote the associated unitary operator by $U_\vartheta$. Following this operator by a partial Fourier transform $\mathcal{F}_v$ in the $v$-variable, we obtain a unitary equivalence
\begin{equation} \label{eqn:dir_int_STFT} \Pi
\simeq
\int_{\R^2}^{\oplus}
\chi_{u,\xi}\,du\,d\xi,
\end{equation}
where
\[
\chi_{u,\xi}(x,\omega,t)
=
e^{2\pi i(\omega u-x\xi)}.
\] We have thus obtained a multiplicity-free decomposition of $\Pi$ into characters, i.e. continuous homomorphisms $\mathbb{H} \to \mathbb{T}$, the circle group. This may seem surprising at first; however, in the conjugation action the scalars contributed by the central variable $t$ cancel, and thus $S$ is in fact a representation of the quotient group $\mathbb{H} / Z \cong \mathbb{R}^2$.  To obtain an explicit condition on $g \in L^2(\mathbb{R})$ to guarantee operator recovery, we compute 
\[ \mathcal{F}_v \circ U_\vartheta (g \otimes g) = \int_{\mathbb R}
g\left(v+\frac u2\right)
\overline{
g\left(v-\frac u2\right)
}
e^{-2\pi i v\xi}\,dv,\]
and the right-hand side turns out to be the \textit{symmetric ambiguity function} $\mathcal{A}_s(g)$ of $g$ with respect to itself. Hence our approach has recovered a well-known sufficient criterion in the context of STFT phase retrieval, see e.g. \cite{MR3500231,grohs2020PR}.

In order to compare it with already established phase retrieval criteria \cite{grohs2020PR}, but also with the injectivity criterion for the Berezin transform from \cite{MR3335510}, we consider 
\[
V_gg(u,\xi)
=
\int_{\mathbb R}
g(y)\overline{g(y-u)}
e^{-2\pi i\xi y}\,dy,
\] the short-time Fourier transform of $g$ with respect to itself. The substitution
\[
y=v+\frac u2,
\]
allows to establish
\[
\mathcal A_s g(u,\xi)
=
e^{\pi iu\xi}V_gg(u,\xi).
\]
Since the factor \(e^{\pi iu\xi}\) is unimodular,
\[
\mathcal A_s g(u,\xi)\neq0
\quad\Longleftrightarrow\quad
V_gg(u,\xi)\neq0, \,\, (\mbox{ for a.e.} (u,\xi))
\]
which shows that we recover the criteria from  \cite{MR3335510,MR3500231,grohs2020PR}.

We point out that a similar analysis applies to finite Heisenberg groups.

\section{Proof of Theorem \ref{thm:exists_vector}}

\label{sect:proof_exists}

First some notation:  We let $w_H$ denote the weight from the admissibility condition (\ref{eqn:adm_gen}). Again, we will work exclusively in Fourier domain. Given $F \in L^2(\mathbb{R}^n) \cap L^\infty(\mathbb{R}^n)$ and $h \in H$, we define
\[
\Phi_{h,F} (x) = F(h^Tx) \overline{F(h^T(x+\xi_0))} ~, 
\] and 
\[ 
\mathcal{K}_F = \overline{\mathrm{span} \{ \Phi_{h,F} : h \in H \}} \subset L^2(\mathbb{R}^n)~. \]
We need to construct $F \in L^2(\mathbb{R}^n) \cap L^\infty(\mathbb{R}^n)$ such that $\mathcal{K}_F = L^2(\mathbb{R}^n)$, and in addition 
\begin{equation} \label{eqn:adm_F}
\int_{\mathbb{R}^n} |F(x)|^2 w_H(x) dx < \infty~.
\end{equation} Then the inverse Plancherel transform $f$ of $F$ will be the function proving Theorem \ref{thm:exists_vector}.

Let
\[
  E=\{-\xi_0,0,\xi_0,2 \xi_0\}.
\] We define a cuboid $I \subset \mathbb{R}^n$ to be a Cartesian product of open bounded intervals, i.e. a set of the form
\[
I = \prod_{i=1}^n (a_i,b_i)~.
\] We let $\mathrm{diam}(I)$ denote the Euclidean diameter of $I$. We define the set 
\[
\mathcal{I} = \{ I \subset \mathbb{R}^n ~:~ I \mbox{ cuboid with rational corners and } \mathrm{diam}(I) < |\xi_0|/4, \forall e \in E: \overline{I+e} \subset \mathcal{O} \}~.
\] We note that $\mathcal{I}$ is countable.
A crucial step in the general proof is to reduce the desired density statement to the approximation of characteristic functions of sets in $\mathcal{I}$. The following lemma is therefore important:
\begin{lemma} The set 
\[
\{ \mathbf{1}_I : I \in \mathcal{I} \} \subset L^2(\mathbb{R}^n)
\] has dense span. 
\end{lemma}
\begin{proof}
Let 
\[
\mathcal{K} = \overline{\mathrm{span}(\mathbf{1}_I : I \in \mathcal{I})}.
\]
Let $\widetilde{\mathcal{O}} = \bigcap_{e \in E} \mathcal{O}-e$. Then $\widetilde{\mathcal{O}} \subset \mathbb{R}^n$ is an open subset of full measure, and $\mathcal{I}$ consists of all cuboids with diameter less than $|\xi_0|/4$ whose closure is contained in $\widetilde{\mathcal{O}}$.

Since arbitrary cuboids with rational corners are finite disjoint unions of cuboids with rational corners and diameter less than $|\xi_0|/4$ (up to null sets), $\mathcal{K}$ contains all characteristic functions of arbitrary cuboids $J \subset \widetilde{\mathcal{O}}$ with rational corners and closure contained in $\widetilde{\mathcal{O}}$. Taking limits then yields all characteristic functions of cuboids $J \subset \widetilde{\mathcal{O}}$ with arbitrary corners. 

Every open subset $U \subset \widetilde{\mathcal{O}}$ is the (countable) union of cuboids in $\mathcal{I}$. Since the difference $J \setminus J'$ of cuboids is the finite union of cuboids (up to null sets), we even obtain $U$ as the countable \textit{disjoint} union of cuboids (up to null sets). Hence after taking limits, we find $\mathbf{1}_U \in \mathcal{K}$ for all open sets $U \subset \widetilde{\mathcal{O}}$ of finite measure. 

Now outer regularity yields that the indicator functions of arbitrary Borel sets of finite measure are in $\mathcal{K}$. Finite linear combinations of the latter are Borel step functions, which are known to be dense in $L^2(\widetilde{\mathcal{O}})= L^2(\mathbb{R}^n)$.
\end{proof}

Hence it will suffice to prove the inclusion 
\begin{equation} \label{eqn:suff_dense}
\{ \mathbf{1}_I : I \in \mathcal{I} \} \subset \mathcal{K}_F 
\end{equation}

We enumerate
$\mathcal I$ as
\[
  I_1,I_2,I_3,\dots
\]
in such a way that every element of $\mathcal I$ occurs infinitely often. The  strategy for constructing the desired function $F$ can be briefly summarized as follows: We aim to construct $F$ together with a sequence $(h_n)_{n \in \mathbb{N}} \subset H$ such that 
\[
a_n^{-2} \Phi_{h_n,F} \approx \mathbf{1}_{I_n}~,
\] for suitable amplitudes $a_n >0$. The additional challenge for the construction process is that the approximation error should go to zero, as $n \to \infty$. We first need a placement lemma that encapsulates the central idea of "cutting out" convenient pieces of $F$.  

\begin{lemma} \label{lem:placement}
Let $I\in\mathcal I$ and let $P\subset\mathcal{O}$ such that $\overline{P} \subset \mathcal{O}$ is compact. Then there exists $h \in H$ such that, with
\[
  A=h^T I,\qquad B=h^T(I+\xi_0)=A+h^T \xi_0,
\]
the sets $A$ and $B$ are disjoint from $P$ and from each other, and, if
\[
  S=P\cup A\cup B,
\]
then $\overline{S} \subset \mathcal{O}$ is compact, and 
\[
  S\cap (S-h^T \xi_0)=A.
\] More precisely
\begin{equation} \label{eqn:AB}
x \in S \cap (S-h^T \xi_0) \Longleftrightarrow x \in A \mbox{ and } x+h^T \xi_0 \in B~.
\end{equation}
\end{lemma}

\begin{proof}
We aim to choose $h \in H$ such that  
\[
 h^T I = S \cap (S- h^T \xi_0) = (P \cup h^T I \cup h^T (I+\xi_0)) \cap ((P-h^T \xi_0) \cup h^T (I -\xi_0) \cup h^T I) ~.
\] One can rewrite the expression on the right-hand side as a union of nine intersections, and note that all intersections of the type $(I + k_1 \xi_0) \cap (I + k_2 \xi_0)$, for distinct $k_1,k_2 \in \mathbb{Z}$, are empty by the assumption on the diameter of $I$. Hence, after sorting terms, we find that it is sufficient to guarantee
\begin{equation}
    \label{eqn:cutout}
    P \cap h^T \left(\bigcup_{e \in E} e+I\right) = \emptyset~,~P \cap (P-h^T \xi_0) = \emptyset~.
\end{equation}
Pick any sequence $(h_k)_{k \in \mathbb{N}} \subset H$ such that $|h^T \xi_0| \to \infty$. Hence $h_k \to \infty$ in $H$, meaning that any fixed compact subset of $H$ only contains finitely many elements of the sequence. Since $P$ is bounded, it follows that $P \cap P - h_k^T \xi_0 = \emptyset$ holds for all sufficiently large $k$. 

In order to guarantee the first intersection, we note that $P$ and $J = \left(\bigcup_{e \in E} e+I\right)$ have compact closure in $\mathcal{O}$. Since the stabilizer of $\xi_0$ is compact, the quotient map $q: H \ni h \mapsto h^T \xi_0 \in \mathcal{O}$ is proper, which means that the preimages $q^{-1}(P)$ and $q^{-1}(J)$ are relatively compact in $H$. Furthermore, direct calculation yields 
\[
P \cap h^T J = \emptyset \Longleftrightarrow h \not\in \left( q^{-1}(J) \right)^{-1} q^{-1}(P) ~.
\] The product set on the right hand side is relatively compact in $H$,
hence $h_k \to \infty$ entails that 
\[
P \cap h_k^T J \not=\emptyset~
\] only holds for finitely many $k$. Thus choosing $h = h_k$, for $k$ sufficiently large, guarantees both equalities in (\ref{eqn:cutout}).
\end{proof}

We next construct the support of $F$. The following lemma follows directly by inductive application of Lemma \ref{lem:placement}.
\begin{lemma} \label{lem:ind_placement} There exists a sequence $(h_n)_{n \in \mathbb{N}} \subset H$, such that 
\[
  A_n=h_n^T I_n,
  \qquad
  B_n=h_n^T(I_n+\xi_0), \qquad P_n = \bigcup_{k \le n} A_k \cup B_k
\] satisfy
\begin{equation} \label{eqn:AnBn}
x \in P_{n} \cap (P_{n}-h_{n}^T \xi_0) \Longleftrightarrow x \in A_n \mbox{ and } x+h_n^T \xi_0 \in B_n~.
\end{equation}
\end{lemma}

\begin{proof}[Proof of Theorem \ref{thm:exists_vector}]
Let the sequences $(h_n)_{n \in \mathbb{N}}$, $(A_n)_{n \in \mathbb{N}}$ and $(B_n)_{n \in \mathbb{N}}$ be chosen as in Lemma \ref{lem:ind_placement}. We will construct $F$ as
\[
F = \sum_{n=1}^\infty a_n (\mathbf{1}_{A_n} + \mathbf{1}_{B_n}) ~,
\] with suitable chosen $a_n >0$. 

We let $F_0 = 0$.
The $a_n$ are picked recursively. So assume that $a_1,\ldots,a_{n-1}$ Set $\varepsilon_n=2^{-n}$. After stage $k$ has been completed we
will have determined a positive auxiliary constant $\rho_k$, which will be used to define the $a_n$ for $n>k$. These constants are essentially book-keeping devices used to control tail estimates. 

Before choosing $a_n$, define
\[
  \eta_{n-1}=\min(1,\rho_1,\dots,\rho_{n-1}),
\]
with $\eta_0=1$. Choose $a_n>0$ so small that, for
\[
  f_n=a_n(\one_{A_n}+\one_{B_n}),
\]
one has
\begin{equation} \label{eqn:choice_an}
  \norm{f_n}_2\le 2^{-n}\eta_{n-1},
  \qquad
  \norm{f_n w_H^{1/2}}_2 \le 2^{-n} \eta_{n-1}~,
  \norm{f_n}_\infty\le 2^{-n}\eta_{n-1}~,
\end{equation}
where $w_H$ is the weight from the admissibility condition associated to $H$.
This is possible because shrinking $a_n$ allows to shrink all norms in (\ref{eqn:choice_an}) simultaneously. Also, recall that $ \overline{A_n \cup B_n} \subset \mathcal{O}$ is compact by construction, hence $w_H$ is bounded on $A_n \cup B_n$. Put
\[
  F_n=F_{n-1}+f_n.
\]
Now define
\begin{equation} \label{eqn:choice_rhon}
  \rho_n=
  \min\left(
    1,
    \frac{a_n^2\varepsilon_n|\det{h_n}|^{1/2}}
         {1+\norm{F_n}_\infty+\norm{F_n}_2}
  \right)>0.
\end{equation}
This completes the recursive step.

Because
\[
  \sum_{n=1}^{\infty}\norm{f_n}_2<\infty,
  \qquad
  \sum_{n=1}^{\infty}\norm{f_n}_\infty<\infty,
\]
the series
\[
  F=\sum_{n=1}^{\infty} f_n = \lim_{n \to \infty} F_n
\]
converges both in $L^2(\R^n)$ and in $L^\infty(\R^n)$. Thus
$F\in L^2(\R^n)\cap L^\infty(\R^n)$, and it is nonnegative and real-valued.

The admissibility condition follows similarly:
\[
\| F w_H^{1/2} \|_2 \le \sum_{n \in N} \| f_n w_H^{1/2} \|_2 < \infty~.
\]

It remains to prove (\ref{eqn:suff_dense}). Fix $n \ge 2$. Since $F_n$ is essentially supported in $P_n$, Lemma \ref{lem:ind_placement} entails that $\Phi_{h_n,F_n}$ is essentially supported on $I_n$, in fact 
\begin{equation} \label{eqn:cut_out_In}
  \Phi_{h_n,F_n}=a_n^2\one_{I_n}, 
\end{equation}
To see this, note that 
\[
\Phi_{h_n,F_n}(x) = F_n(h_n^T x) \overline{F_n(h_n^T(x+\xi_0))} \not= 0
\]
holds if and only if 
\[
h_n^T x \in P_n \cap (P_n - h_n^T \xi_0)~. 
\] Now (\ref{eqn:AnBn}) entails the desired equality. 

In order to transfer (\ref{eqn:cut_out_In}) (approximately) to $F$ instead of $F_n$, 
let
\[
  R_n=F-F_n.
\]
For every $m>n$, the choice of $a_m$  and $\eta_{m-1}$ gives
\[
  \norm{f_m}_2\le 2^{-m}\eta_{m-1} \le 2^{-m} \rho_n,
  \qquad
  \norm{f_m}_\infty\le 2^{-m} \eta_{m-1} \le 2^{-m}\rho_n.
\]
Summing over $m$ we obtain
\[
  \norm{R_n}_2\le \rho_n,
  \qquad
  \norm{R_n}_\infty\le \rho_n.
\]

Now, given any $n \in \mathbb{N}$, plugging in definitions yields 
\begin{eqnarray*} 
\lefteqn{\Phi_{h_n,F}(x)-a_n^2\one_{I_n} (x)} \\ & = & \Phi_{h_n,F_n+R_n}(x) -\Phi_{h_n,F_n} (x) \\
& = & R_n(h_n^T x) \overline{F_n(h_n^T(x+\xi_0))} + F_n(h_n^T x) \overline{R_n(h_n^T(x+\xi_0))} + R_n(h_n^T x) \overline{R_n(h_n^T(x+\xi_0))}~.
\end{eqnarray*}
The change of variables $t=h_n^T x$ and the triangle inequality yield 
\[
\begin{aligned}
  &\norm{\Phi_{h_n,F}-a_n^2\one_{I_n}}_2 \\
  &\quad \le |\det(h_n)|^{-1/2}
  \Big(
       \norm{F_n}_\infty\norm{R_n}_2
      +\norm{R_n}_\infty\norm{F_n}_2
      +\norm{R_n}_\infty\norm{R_n}_2
  \Big) \\
  &\quad \le |\det(h_n)|^{-1/2} \rho_n
     \bigl(\norm{F_n}_\infty+\norm{F_n}_2+\rho_n\bigr) \\
  &\quad \le a_n^2\varepsilon_n.
\end{aligned}
\]
Here the last inequality is due to (\ref{eqn:choice_rhon}).  
Now given any $I \in \mathcal{I}$, our choice of enumeration guarantees the existence of a sequence $n_k \to \infty$ with $I_{n_k} = I$ for all $k \in \mathbb{N}$. We then get 
\[
\| a_{n_k}^{-2} \Phi_{h_{n_k},F} - \mathbf{1}_I \|_2 \le \varepsilon_{n_k} \to 0~,k \to \infty~,
\]
which implies $\mathbf{1}_I \in \mathcal{K}_F$. Hence (\ref{eqn:suff_dense}) is shown,  and the proof is finished.  
\end{proof}

\begin{remark} The main purpose of the additional condition $\widehat{f} \in L^\infty(\mathbb{R}^n)$ in the proof of Theorem \ref{thm:rec_cond} is to guarantee that the map $h \mapsto \Phi_h$ is continuous, allowing to replace an a.e. condition from Theorem \ref{thm:section-free} by a condition holding on all of $H$. This requirement is not just convenient notationally, allowing a more succinct formulation of Theorem \ref{thm:rec_cond}, but turns out to be important also for the success of our proof of Theorem \ref{thm:exists_vector}. Observe that this proof relies on the choice of a suitable sequence $(h_k)_{k \in \mathbb{N}} \subset H$ with the property that $\mathrm{span} (\Phi_{h_k})_{k \in \mathbb{Z}} = L^2(\mathbb{R}^n)$. Since the elements of the sequence constitute a null set, this would fail to prove the a.e. condition. 
\end{remark}

\section*{Closing remarks}
    Continuous wavelet transforms with explicit inversion formulae have been constructed for more general classes of dilation groups, and it is conceivable that the results of this paper extend to more general dilation groups. Note however that the proofs of our main theorems repeatedly use both assumptions on the dual action (open orbit and compact stabilizer); hence any generalization will require substantial adaptations. 

    The contrast between the phase retrieval and operator recovery properties can be further sharpened by considering the stability properties of the various problems. Recall that the linear wavelet transform is isometric, which allows robust reconstruction via the wavelet inversion formula. By contrast, the phase retrieval problem is well-known to be unstable in infinite dimensions \cite{cahill2016PR,alaifari2017PRcont}. The underlying reason for this instability is the existence of signals that can be written as sums of components whose wavelet transforms have approximately disjoint supports, and these signals are fairly easy to construct for any wavelet transform (see e.g. Example 4.8 in \cite{fuehr2025cheeger}).  

    As a consequence, the problem of operator recovery is unstable as well, at least as long as one tries to reconstruct $B \in HS(L^2(\mathbb{R}^n))$ from its Hilbert-Schmidt scalar products with elements in the orbit of $f \otimes f$ under $\Pi$. Somewhat intriguingly, in many cases the conjugation representation $\Pi$ turns out to be square integrable in a more generalized sense (see e.g. \cite[Chapter 2]{fuehr2005abstract}), which means that it is reducible, but for suitably chosen $A \in HS(L^2(\mathbb{R}^n))$ the associated (generalized) Berezin transform $\mathfrak{W}_A: HS(L^2(\mathbb{R}^n)) \to L^2(G)$ is \textit{isometric}, just as in the irreducible case. In this case, stable linear reconstruction of $B$ from $\mathfrak{W}_A B$ can be achieved by integration against Haar measure \cite[Proposition 2.11]{fuehr2005abstract}. We refrain from going more into detail, since generalized Berezin transforms are not in the focus of this paper.

    

\section*{Acknowledgements}
I thank G\"otz Pfander for sharing valuable material regarding the proof of Theorem \ref{thm:exists_vector}, and Felix Voigtlaender for helpful communication. 

\printbibliography
\end{document}